\documentclass[11pt]{article}
\usepackage[a4paper,margin=27mm]{geometry}
\usepackage{amsmath,amssymb,amsthm}
\usepackage[hidelinks]{hyperref}
\newtheorem{theorem}{Theorem}
\newtheorem{lemma}[theorem]{Lemma}
\newtheorem{corollary}[theorem]{Corollary}
\theoremstyle{remark}
\newtheorem{remark}{Remark}
\theoremstyle{plain}
\usepackage{placeins}
\newcommand{\ud}{\underline}
\usepackage{adjustbox}
\usepackage{xcolor}
\usepackage{tikz}
\usetikzlibrary{arrows.meta}
\title{A solution to Wojda’s conjecture on digraph packing}
\author{Maciej Cisi\'nski\thanks{Research partially supported
by the Polish Ministry of Science and Higher Education.} \\
\small Faculty of Applied Mathematics\\[-0.8ex]
\small AGH University\\[-0.8ex]
\small Krak\'ow, Poland\\
\small\tt cisinski@agh.edu.pl \and Andrzej \.{Z}ak\footnotemark[1]\\
\small Faculty of Applied Mathematics\\[-0.8ex]
\small AGH University\\[-0.8ex]
\small Krak\'ow, Poland\\
\small\tt zakandrz@agh.edu.pl
} 
\begin{document}
\maketitle

\begin{abstract}
We prove the fixed-$m$ case of Wojda's conjecture: for every fixed
integer $m\ge2$ and all sufficiently large $n$, any two $n$-vertex
digraphs $D,D'$ satisfying
\[
|A(D)|\le n-m
\qquad\text{and}\qquad
|A(D')|\le 2n-\left\lfloor\frac{n}{m}\right\rfloor-1
\]
pack.
Combined with earlier results, the fixed-$m$ bound establishes
Wojda's conjecture for all sufficiently large $n$ and every
$2\le m\le n/2$.
\end{abstract}

\section{Introduction}

Two digraphs of the same order pack if their vertices can be
identified so that no arc of one digraph coincides with an arc
of the other. Equivalently, one digraph can be embedded into the
directed complement of the other. The orientation of each arc
matters, and opposite arcs are allowed. A central question is how
many arcs the two digraphs may have while a packing is still
guaranteed, regardless of their structure.

In 1985, Wojda~\cite{W} asked for the smallest integer $\mu(n,k)$
such that some two $n$-vertex digraphs with $k$ and $\mu(n,k)$ arcs
do not pack. For $2\le m\le n/2$, he conjectured that
\[
\mu(n,n-m)=2n-\left\lfloor\frac nm\right\rfloor.
\]
Thus, if the first digraph has $n-m$ arcs, the conjecture determines
the sharp threshold for the number of arcs in the second.
The matching examples consist of a union of directed stars in
one digraph and arcs concentrated at a single vertex in the other;
we recall the construction at the end of the paper.

An early general packing result of Benhocine, Veldman and
Wojda~\cite{BVW} implies that any two $n$-vertex digraphs $D,D'$
pack whenever
\begin{equation}\label{eq:sum}
|A(D)|+|A(D')|\le2n-2.
\end{equation}
This bound is best possible in general. Wojda's conjecture predicts
that a considerably larger total is possible when the smaller
digraph has fewer than $n-1$ arcs.

Konarski and \.{Z}ak~\cite{KZ} proved the conjecture for
$m\ge\sqrt{8n}+418275$. More recently, Cisi\'nski and
\.{Z}ak~\cite{CZ} established it whenever $m\ge93$ and $n\ge31m$.
Together these results cover every $m\ge93$ once $n$ is
sufficiently large. The remaining range therefore reduces to
finitely many fixed values of $m$. Our main result treats every
fixed $m\ge2$.

\begin{theorem}\label{thm:fixed}
For every fixed integer $m\ge2$, there exists an integer $n_0(m)$
such that, for every $n\ge n_0(m)$, any two $n$-vertex digraphs
$D,D'$ satisfying
\begin{equation}\label{eq:bounds}
|A(D)|\le n-m,
\qquad
|A(D')|\le 2n-\left\lfloor\frac{n}{m}\right\rfloor-1
\end{equation}
pack.
\end{theorem}

Combining Theorem~\ref{thm:fixed} with the two earlier results
settles Wojda's conjecture for all sufficiently large $n$ and every
$2\le m\le n/2$, see Corollary~\ref{cor:all}.

Our approach is inspired in
part by Fang and Hou~\cite{FH} and by \.{Z}ak~\cite{Z4}, in their
work on the Erd\H{o}s--Mullin five-edge and Erd\H{o}s four-edge
intersection problems, respectively. We adapt the strategy of
prescribing the images of a small set of vertices and then
completing the packing in the sparse remainder to the directed
setting, where the directions of the arcs must also be respected.

\section{Notations}
Vertices, vertex sets and subdigraphs on the source side, i.e. in $D$, are
denoted without primes, and those on the target side, i.e. in $D'$ with primes.
Generic notation in statements about an arbitrary digraph is
exempt from this convention.

All digraphs considered in this paper are finite and have no loops
or repeated arcs. Opposite arcs are allowed: for distinct vertices
$x$ and $y$, both $xy$ and $yx$ may be present. We write $V(D)$
and $A(D)$ for the vertex set and the arc set of a digraph $D$,
respectively. Its order is $|V(D)|$, and its number of arcs is
$|A(D)|$.

For a vertex $v\in V(D)$, its out-neighborhood and in-neighborhood
are defined by
\[
N_D^+(v)=\{u\in V(D):vu\in A(D)\},
\qquad
N_D^-(v)=\{u\in V(D):uv\in A(D)\}.
\]
The corresponding outdegree and indegree are
\[
d_D^+(v)=|N_D^+(v)|,
\qquad
d_D^-(v)=|N_D^-(v)|,
\]
and the total degree of $v$ is
\[
d_D(v)=d_D^+(v)+d_D^-(v).
\]
Thus, if both $vu$ and $uv$ are present, they contribute two
to $d_D(v)$.

The underlying simple graph $\ud D$ has vertex set $V(D)$,
with an edge $\{x,y\}$ whenever at least one of the arcs $xy$
and $yx$ belongs to $A(D)$. We use the unsigned notation
\[
N_D(v)=N_D^+(v)\cup N_D^-(v)
\]
for the neighborhood of $v$ in $\ud D$. In particular,
$|N_D(v)|$ counts distinct neighbors, whereas $d_D(v)$ counts
incident arcs. A complete non-neighbor of $v$ is a vertex
$u\ne v$ such that neither $vu$ nor $uv$ belongs to $A(D)$.
Unless a direction is specified, neighborhoods and adjacency
refer to the underlying simple graph.

For a digraph $H$ and $S\subseteq V(H)$, let $H[S]$ be the subdigraph induced
by $S$, and write $H-S=H[V(H)\setminus S]$; for a single
vertex we also write $H-v$. For a set of vertices, put
\[
N_H(S)=\bigcup_{v\in S}N_H(v).
\]
For $v\in V(H)\setminus S$, write
\[
d_H(v,S)=|N_H^+(v)\cap S|+|N_H^-(v)\cap S|.
\]
Thus $d_H(v,S)$ counts the arcs joining $v$ to $S$,
with opposite arcs counted separately.

A set of vertices is independent if no arc joins two
of its vertices. A set $Z\subseteq V(H)$ covers an arc
if it contains at least one endpoint of that arc.
The number of arcs covered by $Z$ is
\[
|A(H)|-|A(H-Z)|.
\]
In particular,
\[
\sum_{z\in Z}d_H(z)
=|A(H)|-|A(H-Z)|+|A(H[Z])|.
\]

For a digraph $H$, its maximum total degree is
\[
\Delta(H)=\max_{v\in V(H)}d_H(v).
\]
For a simple graph $G$, $E(G)$ denotes its edge set,
and $d_G(v)$ and $\Delta(G)$ are the usual degree and
maximum degree. Thus $\Delta(\ud H)$ counts distinct
neighbors, whereas $\Delta(H)$ counts incident arcs.
We take the maximum degree of an empty graph to be zero.

A weak component of a digraph is the subdigraph induced by
the vertex set of a connected component of its underlying
simple graph. We call a weak component an oriented
tree-component if its underlying graph is a tree and it
contains no pair of opposite arcs. Thus, an oriented
tree-component is obtained by assigning one direction to
each edge of a tree. We include an isolated vertex as an
oriented tree-component of order one.

A packing of a digraph $D$ into a digraph $D'$ is an injection
\[
f:V(D)\longrightarrow V(D')
\]
such that
\[
xy\in A(D)\quad\Longrightarrow\quad
f(x)f(y)\notin A(D').
\]
In other words, after relabeling the vertices of $D$ according
to $f$, no arc of $D$ coincides with an arc of $D'$. The
direction matters: the presence of $f(y)f(x)$ in $A(D')$
does not itself create a conflict with the arc $xy$.
We say that $D$ and $D'$ pack if such an injection exists.
When the two digraphs have the same order, every such injection
is a bijection.

A partial packing of $H$ into $H'$ is an injection
$\phi:P\to V(H')$, where $P\subseteq V(H)$, satisfying
\[
xy\in A(H),\quad x,y\in P
\quad\Longrightarrow\quad \phi(x)\phi(y)\notin A(H').
\]
We write $\operatorname{dom}(\phi)=P$.
For any injection $\phi:P\to V(H')$, a conflict is an arc
$xy\in A(H[P])$ such that $\phi(x)\phi(y)\in A(H')$.

\section{Proof setup}

Throughout the proof, $m\ge2$ is fixed, and we write
$q=\lfloor n/m\rfloor$. All asymptotic notation refers to
$n\to\infty$ with $m$ fixed. In particular, a quantity is $o(n)$
if its ratio to $n$ tends to zero along the sequence under
consideration. Constants may depend on $m$ but not on $n$.

The bound $|A(D)|\le n-m$ guarantees that $D$ has at least
$m$ oriented tree-components. To see this, let $H$ be a weak
component of $D$. If $H$ is an oriented tree-component, then
\[
|A(H)|=|V(H)|-1.
\]
Otherwise, either its underlying graph contains a cycle,
or $H$ contains a pair of opposite arcs. In the first case,
the connected underlying graph has at least $|V(H)|$ edges.
In the second case, it has at least $|V(H)|-1$ edges, and
the opposite pair contributes an additional arc. In either
case,
\[
|A(H)|\ge |V(H)|.
\]

Let $c$ be the number of oriented tree-components of $D$.
Summing over all weak components gives
\[
m\le n-|A(D)|
  =\sum_H\bigl(|V(H)|-|A(H)|\bigr)
  \le c.
\]
Hence $c\ge m$, as claimed.

\section{Completion tools}

We first record a degree estimate used repeatedly below.
We then recall a list-packing lemma of Fang and Hou and prove
a completion lemma for a very sparse source digraph.

\begin{remark}\label{remark}
For every digraph $H$ and integer $d_0\ge0$,
\[
|\{v\in V(H):d_H(v)\le d_0\}|
\ge |V(H)|-\frac{2|A(H)|}{d_0+1}.
\]
\end{remark}
\begin{proof}Indeed, every vertex of degree greater than $d_0$
has degree at least $d_0+1$, so
\[
(d_0+1)|\{v\in V(H):d_H(v)>d_0\}|
\le\sum_{v\in V(H)}d_H(v)
=2|A(H)|.
\]
Subtracting the resulting upper bound from $|V(H)|$
gives the claim.
\end{proof}

The following lemma concerns simple graphs and permits forbidden
vertex assignments. For a simple graph $H$, we write $E(H)$
for its edge set and $\Delta(H)$ for its maximum degree.
Let $V,V'$ be disjoint vertex sets, and let $Y$ be a bipartite
graph with parts $V,V'$. An edge $\{x,w'\}\in E(Y)$ means
that the assignment $f(x)=w'$ is forbidden. The maximum degree
$\Delta(Y)$ is taken over both parts: it bounds both the number
of forbidden images of any source vertex and the number of
source vertices forbidden from using any given image.

\begin{lemma}[Fang--Hou {\cite[Lemma~2.3]{FH}}]\label{lem:list}
Let $F,F'$ be simple graphs on disjoint vertex sets $V,V'$ of
size $N$, where $N$ is sufficiently large, and let $Y$ be a
bipartite graph with parts $V,V'$. Suppose that
\[
|E(F)|,|E(F')|\le3N,
\qquad
\Delta(F),\Delta(F'),\Delta(Y)\le10^{-3}N.
\]
Then there exists a bijection $f:V\to V'$ such that
\[
\{x,y\}\in E(F)
\quad\Longrightarrow\quad
\{f(x),f(y)\}\notin E(F'),
\]
and
\[
\{x,f(x)\}\notin E(Y)
\qquad\text{for every }x\in V.
\]
Thus, $f$ packs $F$ with $F'$ while avoiding all forbidden
vertex assignments.
\end{lemma}

Let $\phi:S\to S'$ be a partial packing of $D,D'$, and put
\[
U=V(D)\setminus S,
\qquad
U'=V(D')\setminus S'.
\]
An assignment $u\mapsto u'$, with $u\in U$ and $u'\in U'$,
is forbidden if it creates a conflict with $\phi$; that is,
if some $x\in S$ satisfies
\[
xu\in A(D),\quad \phi(x)u'\in A(D'),
\]
or
\[
ux\in A(D),\quad u'\phi(x)\in A(D').
\]
A bijection from $U$ to $U'$ that packs $\ud D[U]$ with
$\ud{D'}[U']$ and avoids all forbidden assignments extends
$\phi$ to a packing of $D,D'$. Indeed, the partial packing
handles arcs within $S$, the forbidden assignments handle
arcs between $S$ and $U$, and the underlying graph packing
handles arcs within $U$.

For a partial packing $\phi:P\to V(F')$ of a digraph $F$
into a digraph $F'$, define the bipartite graph $B_\phi$
with parts
\[
V(F)\setminus P
\qquad\text{and}\qquad
V(F')\setminus \phi(P),
\]
regarded as disjoint vertex sets. A pair $\{u,u'\}$
is an edge of $B_\phi$ if assigning $u$ to $u'$ would
create a conflict with $\phi$. Equivalently, some $x\in P$
satisfies either
\[
xu\in A(F),\quad \phi(x)u'\in A(F'),
\]
or
\[
ux\in A(F),\quad u'\phi(x)\in A(F').
\]
Thus $d_{B_\phi}(u)$ counts the unused images forbidden
for $u$ by the prescribed assignments. All degrees
in $B_\phi$ below refer to this original partial packing.
The maximum degree over an empty part is understood
to be zero.

The next lemma handles a very sparse source digraph
when these restrictions affect at most one unassigned
vertex.

\begin{lemma}[One-list sparse completion]\label{lem:one-list}
Let $F,F'$ be digraphs of order $N$, with
$|A(F)|=o(N)$ and $|A(F')|=O(N)$.
Let $\phi:P\to V(F')$ be a partial packing with $|P|=O(1)$.
Suppose that at most one vertex in $V(F)\setminus P$
has positive degree in $B_\phi$.

If such a vertex $u$ exists, suppose it has a list
of at least $\delta N$ images in $V(F')\setminus \phi(P)$,
none adjacent to $u$ in $B_\phi$, where $\delta>0$
is fixed. Then, for sufficiently large $N$, $\phi$
extends to a packing of $F,F'$, respecting the list
when present.
\end{lemma}

\begin{proof}
If the vertex $u$ exists, choose its image uniformly
from its list, then complete the assignment by a
uniform bijection between the remaining vertices
and images. Otherwise, choose a uniform bijection
extending $\phi$.

No arc incident with $P$ can create a conflict.
Arcs within $P$ are handled by $\phi$. For an arc with
exactly one endpoint in $P$, a conflict would give
an edge of $B_\phi$ between its other endpoint and its
chosen image. This is impossible: every unassigned
vertex other than $u$ has degree zero in $B_\phi$,
and the image of $u$ is chosen from its allowed list.

Consider two distinct vertices outside $P$ and two
specified distinct images. If neither source vertex
is $u$, then, conditional on the image of $u$ when
present, the probability of these assignments is
at most
\[
\frac{1}{(N-|P|-1)(N-|P|-2)}=O(N^{-2}).
\]
The same bound applies when there is no $u$.
If one source vertex is $u$, the probability is
at most
\[
\frac{1}{\delta N}\cdot\frac{1}{N-|P|-1}
=O(N^{-2}).
\]
Both estimates use $|P|=O(1)$.

Consequently, for each arc of $F$ with both endpoints
outside $P$ and each arc of $F'$, the probability that
the former maps to the latter is $O(N^{-2})$.
The expected number of conflicts is therefore at most
\[
O\!\left(\frac{|A(F)|\,|A(F')|}{N^2}\right)=o(1).
\]
For sufficiently large $N$, this is less than one.
Since the number of conflicts is a nonnegative integer,
some choice has no conflicts and gives the required
packing.
\end{proof}

\section{Covering a tree and additional arcs}

We will include a specified target vertex
in the image of an entire oriented tree-component.
To ensure that the remaining digraphs pack, we may also
need this image to cover additional target arcs.

We first show how to complete a partial packing of
a small oriented tree when the degrees on the source
side of $B_\phi$ are uniformly sublinear.

\begin{lemma}[Greedy tree completion]\label{lem:tree-completion}
Let $D'$ be an $n$-vertex digraph with $|A(D')|<2n$,
and let $T$ be an oriented tree of order at most $n/2$.
If $\phi:P\to V(D')$ is a partial packing satisfying
\[
\max_{u\in V(T)\setminus P}d_{B_\phi}(u)=o(n),
\]
then $\phi$ extends to a packing of $T$ for all
sufficiently large $n$.
\end{lemma}

\begin{proof}
If all vertices of $T$ are already assigned, there
is nothing to prove. Otherwise, let
\[
R'=\{v'\in V(D'):d_{D'}(v')\le16\}.
\]

By Remark~\ref{remark},
\[
|R'|\ge n-\frac{2|A(D')|}{17}
>\frac{13n}{17}>\frac{3n}{4}.
\]

Root the underlying tree of $T$ at any vertex.
Process the unassigned vertices in nondecreasing
distance from the root, choosing all their images
in $R'$.

When assigning a vertex $u$, the original assignments
in $\phi$ exclude at most $d_{B_\phi}(u)$ images.
Among the neighbors of $u$ assigned during this
procedure, only its parent can have been assigned
earlier. If present, that parent's image lies in $R'$
and excludes at most sixteen additional images.

At most $n/2$ target vertices are already used.
Thus the number of available images in $R'$ is
greater than
\[
\frac{3n}{4}-\frac n2-d_{B_\phi}(u)-16
=\frac n4-d_{B_\phi}(u)-16.
\]
By the assumption on the maximum source-side degree
of $B_\phi$, this is positive for all sufficiently
large $n$, uniformly over the vertices being assigned.
Every step therefore preserves the packing property,
and the procedure completes the packing of $T$.
\end{proof}

\begin{lemma}[Covering arcs with small total degree]\label{lem:cover-small}
Let $J'$ be a digraph with at most $n$ vertices and
$|A(J')|=\Theta(n)$. Let $r\ge1$ be an integer with
$r=o(n)$, and let $K'\subseteq V(J')$ have bounded size.
For all sufficiently large $n$, there is a set
$Z'\subseteq V(J')\setminus K'$ satisfying
\[
|Z'|\le r,
\qquad
|A(J')|-|A(J'-Z')|\ge r,
\qquad
\sum_{z'\in Z'}d_{J'}(z')=o(n).
\]
\end{lemma}

\begin{proof}
Let
\[
H'=\{v'\in V(J'):d_{J'}(v')>n^{2/3}\}.
\]

Remark~\ref{remark}, applied with
$d_0=\lfloor n^{2/3}\rfloor$, gives
\[
|H'|\le\frac{2|A(J')|}{\lfloor n^{2/3}\rfloor+1}
=O(n^{1/3}).
\]
 The set $K'$ has bounded
size, so there are at most
\[
|H'\cup K'|(|H'\cup K'|-1)=O(n^{2/3})=o(n)
\]
arcs with both endpoints in $H'\cup K'$. Consequently,
$\Theta(n)$ arcs have at least one endpoint outside
$H'\cup K'$.

Starting with $Z'=\varnothing$, repeatedly choose an
uncovered arc with an endpoint outside $H'\cup K'$
and add such an endpoint to $Z'$. Continue until
$Z'$ covers at least $r$ arcs. This is always possible:
before termination, fewer than $r=o(n)$ arcs are covered,
whereas $\Theta(n)$ arcs have an eligible endpoint.

Each step covers at least one new arc, so at most $r$
vertices are selected. All selected vertices lie outside
$K'$ and have degree at most $n^{2/3}$.

Immediately before the last step, fewer than $r$ arcs
are covered. The last selected vertex covers at most
$n^{2/3}$ additional arcs. Thus the final set $Z'$ covers
at most $r-1+n^{2/3}$ arcs in total.

Every arc incident with $Z'$ is covered, and contributes
at most two to the sum of degrees over $Z'$, depending
on whether one or both endpoints belong to $Z'$. Hence
\[
\sum_{z'\in Z'}d_{J'}(z')
\le2\bigl(|A(J')|-|A(J'-Z')|\bigr)
\le2(r-1+n^{2/3})=o(n),
\]
as required.
\end{proof}

\begin{lemma}[The minimum-outdegree cover]\label{lem:min-out}
Let $J'$ be a digraph and let $S'\subseteq V(J')$ have size
$s\ge1$. There exists a vertex $y'\in S'$ such that
$V(J')\setminus N_{J'}^+(y')$ covers at least
$\min\{|A(J')|,s\}$ arcs.
\end{lemma}

\begin{proof}
Choose $y'\in S'$ with minimum outdegree in $J'$ among
the vertices of $S'$.

An arc is not covered by $V(J')\setminus N_{J'}^+(y')$
precisely when both endpoints belong to $N_{J'}^+(y')$.

If $d_{J'}^+(y')\le1$, this neighborhood contains at most
one vertex and hence no arcs, since $J'$ has no loops.
Thus every arc is covered.

If $d_{J'}^+(y')\ge s$, the arcs leaving $y'$ already provide
at least $s$ covered arcs, since $y'\notin N_{J'}^+(y')$.

It remains to consider
\[
2\le d_{J'}^+(y')\le s-1.
\]
By the choice of $y'$, every vertex of $S'$ has outdegree
at least $d_{J'}^+(y')$. All arcs leaving $S'\setminus N_{J'}^+(y')$
are covered, giving at least
\[
|S'\setminus N_{J'}^+(y')|\,d_{J'}^+(y')
\]
covered arcs.

Each vertex of $S'\cap N_{J'}^+(y')$ can send at most
$d_{J'}^+(y')-1$ arcs into $N_{J'}^+(y')$, because it cannot
send an arc to itself. It therefore sends at least
one arc outside this neighborhood. These give at least
$|S'\cap N_{J'}^+(y')|$ additional covered arcs.
All counted arcs are distinct, since the two groups
have different tails.

Using $|S'\cap N_{J'}^+(y')|\le d_{J'}^+(y')$, the total number
of covered arcs is at least
\[
\begin{aligned}
&|S'\setminus N_{J'}^+(y')|\,d_{J'}^+(y')
  +|S'\cap N_{J'}^+(y')|\\
&\qquad
=s\,d_{J'}^+(y')
 -(d_{J'}^+(y')-1)|S'\cap N_{J'}^+(y')|\\
&\qquad
\ge d_{J'}^+(y')(s-d_{J'}^+(y')+1)
\ge s.
\end{aligned}
\]
The last inequality follows from
\[
d_{J'}^+(y')(s-d_{J'}^+(y')+1)-s
=(d_{J'}^+(y')-1)(s-d_{J'}^+(y'))\ge0.
\]
This proves the claim in every case.
\end{proof}

\begin{lemma}[Covering an arbitrary target vertex]\label{lem:tree-through}
Under the target bound in \eqref{eq:bounds}, for all sufficiently
large $n$, every oriented tree $T$ of order $t\le q$ can be
packed into $D'$ with any specified vertex $v'\in V(D')$
in its image.
\end{lemma}

\begin{proof}
If $t=1$, map the only vertex of $T$ to $v'$.
Hence assume $t\ge2$.

First suppose that $v'$ has at least seventeen missing
in-neighbors and at least seventeen missing out-neighbors,
where only vertices distinct from $v'$ are counted.
Choose a leaf of $T$ and map it to $v'$. Its neighbor must
be mapped to a missing out-neighbor if the leaf's arc
is outgoing, and to a missing in-neighbor otherwise.

We can choose the required image to have total degree
at most $n/4$. By Remark~\ref{remark}, with
$d_0=\lfloor n/4\rfloor$, fewer than sixteen vertices
have total degree greater than $n/4$, whereas there
are at least seventeen candidates in the required direction.

Root $T$ at the chosen leaf and assign the remaining
vertices in order away from it, using only images of
total degree at most $n/4$. The leaf's neighbor has
already been assigned, so every parent of a vertex
still to be assigned has an image of degree at most
$n/4$. At each step there are at least
\[
n-t+1-16\ge n/2+1-16
\]
unused targets of degree at most $n/4$. For sufficiently
large $n$, this exceeds the number of images forbidden
by the parent. Thus the packing can be completed.

We may now assume that $v'$ has at most sixteen missing
neighbors in one direction. Reversing all arcs in both
$T$ and $D'$ preserves the packing condition, so it
suffices to consider
\[
d_{D'}^-(v')=n-1-s,
\qquad 0\le s\le16.
\]
Let $J'=D'-v'$. Subtracting the arcs incident with $v'$
from the target bound gives
\begin{equation}\label{eq:Jbound}
\begin{aligned}
|A(J')|
&=|A(D')|-d_{D'}^-(v')-d_{D'}^+(v')\\
&\le n-q+s-d_{D'}^+(v').
\end{aligned}
\end{equation}
We divide this second case into three subcases according
to the outdegree of $v'$.

If $d_{D'}^+(v')<s$, choose a source of $T$, that is,
a vertex of indegree zero, and map it to $v'$.
Such a vertex exists because an oriented tree is acyclic.
Every arc incident with this source is outgoing, so
the resulting partial packing $\phi$ satisfies
\[
\max_{u\in V(T)\setminus\operatorname{dom}(\phi)}
d_{B_\phi}(u)\le d_{D'}^+(v')<s\le16=o(n).
\]
Lemma~\ref{lem:tree-completion} therefore completes the packing.

Next suppose that
\[
s\le d_{D'}^+(v')\le n-t.
\]
Again map a source of $T$ to $v'$, and map all its
neighbors to distinct vertices outside
$N_{D'}^+(v')\cup\{v'\}$. There are
\[
n-1-d_{D'}^+(v')\ge t-1
\]
such vertices, enough for every neighbor of the source.
These assignments form a partial packing, since the
neighbors of a vertex in a tree are pairwise nonadjacent.

Root $T$ at this source and continue assigning vertices
in order away from it. Every subsequent parent image
lies in $J'$. By \eqref{eq:Jbound},
\[
|A(J')|\le n-q\le n-t,
\]
so each parent image has at most $n-t$ neighbors in $J'$.
At least $n-t+1$ target vertices remain unused at each
step, all belonging to $J'$. A nonadjacent image is
therefore always available.

Finally, suppose that $d_{D'}^+(v')>n-t$. Then
\eqref{eq:Jbound} yields
\[
|A(J')|<t-q+s\le s.
\]
Since $|A(J')|\ge0$, we must have $s\ge1$. Thus $v'$
has a missing in-neighbor. It also has a missing
out-neighbor: \eqref{eq:Jbound} implies
\[
d_{D'}^+(v')\le n-q+s,
\]
and consequently
\[
n-1-d_{D'}^+(v')\ge q-s-1>0
\]
for sufficiently large $n$, since $m$ is fixed and
$s\le16$.

Map a leaf of $T$ to $v'$ and its neighbor to a missing
neighbor in the required direction. Root $T$ at this
leaf and continue away from it. Every subsequent parent
image lies in $J'$ and has at most $|A(J')|<s\le16$
neighbors there. Since at least $n-t+1\ge n/2+1$
targets remain unused at each step, the packing can
again be completed.
\end{proof}

\section{Removing an almost-universal target vertex}

We first handle a target vertex adjacent to all but $o(n)$
other vertices. The idea is to include it in the image of
an entire oriented tree-component of $D$. We will choose
this image to cover enough target arcs that the remaining
digraphs pack by \eqref{eq:sum}.

\begin{lemma}\label{lem:target-universal}
Suppose \eqref{eq:bounds} holds and $D'$ has a vertex $v'$
with
\[
d_{\ud{D'}}(v')=n-o(n).
\]
Then $D,D'$ pack for all sufficiently large $n$.
\end{lemma}

\begin{proof}
Suppose, to the contrary, that there is a sequence of
counterexamples with $n\to\infty$ and $m$ fixed.
Recall that $q=\lfloor n/m\rfloor$.

Let $T$ be a smallest oriented tree-component of $D$.
Since $D$ has at least $m$ such components,
\begin{align}\label{tq}
t=|V(T)|\le q.
\end{align}
Put $N=n-t$ and $J'=D'-v'$, and write
\begin{align}\label{sigma}
d_{\ud{D'}}(v')=n-1-\sigma,
\qquad \sigma=o(n).
\end{align}
The component $T$ has $t-1$ arcs, so
\[
|A(D-T)|
\le n-m-(t-1)=N-m+1.
\]
Deleting $v'$ removes at least $n-1-\sigma$ arcs.
Consequently,
\begin{align}\label{aj'}
|A(J')|
\le 2n-q-1-(n-1-\sigma)
=n-q+\sigma.
\end{align}

We seek a packing $f$ of $T$ into $D'$ such that
$v'\in f(V(T))$ and the set
$f(V(T))\setminus\{v'\}$ covers at least
\begin{equation}\label{eq:r}
r=\max\{0,|A(J')|-(N+m-3)\}
\end{equation}
arcs of $J'$. This is sufficient: after deleting
$f(V(T))$ from $D'$, the digraph $D'-f(V(T))$ has at most
$N+m-3$ arcs. Together with $D-T$, the two remainders
have order $N$ and at most
\[
(N-m+1)+(N+m-3)=2N-2
\]
arcs in total, so they pack by \eqref{eq:sum}.
Their packing combines with $f$ because no arc of $D$
joins $T$ to another component.

If $r=0$, Lemma~\ref{lem:tree-through} supplies the
required packing of $T$. We may therefore pass to
a subsequence on which $r>0$. Then
\[
|A(J')|\ge N+m-2
\]
and, by \eqref{aj'}, \eqref{tq} and \eqref{sigma}, 
\begin{equation}\label{eq:positive-r}
\begin{aligned}
1\le r
&\le(n-q+\sigma)-(n-t+m-3)\\
&=t-q+\sigma-m+3\le\sigma+1=o(n).
\end{aligned}
\end{equation}
In particular,
\(
q-\sigma+m-2\le t\le q,
\)
so 
\begin{align}\label{t=teta(n)}
t=q-o(n)=\Theta(n). 
\end{align}
Also,
\[
N+m-2\le |A(J')|\le n-q+\sigma,
\]
which gives $|A(J')|=\Theta(n)$.

The lower bound on $|A(J')|$ also yields
\begin{equation}\label{eq:v-upper}
\begin{aligned}
d_{D'}(v')
&=|A(D')|-|A(J')|\\
&\le 2n-q-1-(N+m-2)\\
&=n-q+t-m+1
\le n-m+1.
\end{aligned}
\end{equation}

We will repeatedly apply Lemma~\ref{lem:cover-small}
to $J'$, choosing the excluded set $K'$ of bounded size
separately in each case below. Whenever the lemma supplies
a set $Z'$, we have $|Z'|\le r=o(n)$ and
\[
\sum_{z'\in Z'}d_{D'}(z')
\le \sum_{z'\in Z'}d_{J'}(z')+2|Z'|
=o(n).
\]
Indeed, restoring $v'$ can add only the arcs $z'v'$ and $v'z'$
at each $z'\in Z'$, so $d_{D'}(z')\le d_{J'}(z')+2$.
The last equality follows from
$\sum_{z'\in Z'}d_{J'}(z')=o(n)$, supplied by the lemma,
and $2|Z'|\le 2r=o(n)$.

After passing to a further subsequence, either both
$d_{D'}^+(v')$ and $d_{D'}^-(v')$ are at least
$\delta n$ for some fixed $\delta>0$, or one of
them is $o(n)$.

\medskip
\noindent\textit{Case 1: Both the indegree and the outdegree are at least
$\delta n$.}

By \eqref{eq:v-upper}, the number of missing neighbors
in either direction is at least $\delta n$. Indeed,
\[
n-1-d_{D'}^\pm(v')
\ge d_{D'}^\mp(v')+m-2
\ge\delta n.
\]

Choose a leaf $x$ of $T$, with neighbor $u$, and map
$x$ to $v'$. Among the missing neighbors in the
direction required for the image of $u$, choose
a vertex $y'$ of bounded total degree. Such a choice
exists because there are at least $\delta n$
candidates and
\[
\sum_{w'\in V(D')}d_{D'}(w')<4n.
\]
In particular, we can choose $d_{D'}(y')\le4/\delta$.
Map $u$ to $y'$.

Apply Lemma~\ref{lem:cover-small} to $J'$, excluding
the bounded set
\[
K'=(\{y'\}\cup N_{D'}(y'))\cap V(J').
\]
It gives a set $Z'$ covering at least $r$ arcs of $J'$,
with $|Z'|\le r$ and
\[
\sum_{z'\in Z'}d_{D'}(z')=o(n).
\]
No vertex of $Z'$ is adjacent to $y'$.

The forest $T-\{x,u\}$ has an independent set of size
at least $(t-2)/2$. Since $t=\Theta(n)$ (cf. \eqref{t=teta(n)}) and $|Z'|=o(n)$,
we can choose an independent set $X$ in this forest
with $|X|=|Z'|$. Map $X$ bijectively to $Z'$.

These assignments define a partial packing $\phi$.
The arc between $x$ and $u$ maps to an absent arc by the choice
of $y'$. There are no arcs between $x$ and $X$,
none within $X$, and any arc between $u$ and $X$
maps to a nonadjacent pair.

Moreover, the prescribed leaf $x$ has no unassigned
neighbor. Hence
\[
\max_{w\in V(T)\setminus\operatorname{dom}(\phi)}
d_{B_\phi}(w)
\le d_{D'}(y')+\sum_{z'\in Z'}d_{D'}(z')
=o(n).
\]
Lemma~\ref{lem:tree-completion} completes the packing.
Its image contains $v'$ and $Z'$, so it has the
required arc coverage.

\medskip
\noindent\textit{Case 2: At least one of the indegree and outdegree is $o(n)$.}

After reversing all arcs in both digraphs if necessary,
assume that $d_{D'}^+(v')=o(n)$. Write
\[
d_{D'}^-(v')=n-1-s.
\]
Since
\[
n-1-\sigma
=d_{\ud{D'}}(v')
\le d_{D'}^-(v')+d_{D'}^+(v'),
\]
we have $s\le\sigma+d_{D'}^+(v')=o(n)$.

As in \eqref{eq:Jbound},
\[
|A(J')|\le n-q+s-d_{D'}^+(v').
\]
Using $r>0$, $t\le q$, and $m\ge2$, we obtain
\begin{equation}\label{eq:rs}
\begin{aligned}
r
&\le t-q+s-d_{D'}^+(v')-m+3\\
&\le s-d_{D'}^+(v')+1.
\end{aligned}
\end{equation}
Since $r\ge1$, this also implies $d_{D'}^+(v')\le s$.

\smallskip
\noindent\textit{Subcase 2.1: The outdegree
$d_{D'}^+(v')$ is bounded.}

Apply Lemma~\ref{lem:cover-small} to $J'$, excluding
$K'=N_{D'}^+(v')$, to obtain a set $Z'$ covering at
least $r$ arcs. Choose a source $u_0$ of $T$.
The forest $T-u_0$ has an independent set of size
at least $(t-1)/2$, so it contains an independent
set $X$ with $|X|=|Z'|$.

Map $u_0$ to $v'$ and $X$ bijectively to $Z'$.
This defines a partial packing $\phi$: every arc
incident with $u_0$ is outgoing, and
$Z'\cap N_{D'}^+(v')=\varnothing$.
Furthermore,
\[
\max_{w\in V(T)\setminus\operatorname{dom}(\phi)}
d_{B_\phi}(w)
\le d_{D'}^+(v')+\sum_{z'\in Z'}d_{D'}(z')
=o(n).
\]
Lemma~\ref{lem:tree-completion} completes the required
packing.

If the outdegree is bounded on an infinite subsequence,
this construction contradicts the choice of
counterexamples. We may therefore pass to a subsequence
on which
\[
d_{D'}^+(v')\to\infty.
\]
Then $s\to\infty$, and \eqref{eq:rs} gives $r\le s$
for sufficiently large $n$.

\smallskip
\noindent\textit{Subcase 2.2: Some source has at least
$2r$ non-neighbors in $T$.}

Let $u_0$ be such a source. Apply
Lemma~\ref{lem:cover-small} to $J'$ with $K'=\varnothing$,
obtaining a set $Z'$ covering at least $r$ arcs.
The forest induced by the non-neighbors of $u_0$
has at least $2r$ vertices and therefore an independent
set of size at least $r$. Choose within it an
independent set $X$ of size $|Z'|$.

Map $u_0$ to $v'$ and $X$ bijectively to $Z'$.
There are no arcs between $u_0$ and $X$, so these
assignments form a partial packing. The same bound
on the source-side degrees of $B_\phi$ as in Subcase 2.1
is $o(n)$, because $d_{D'}^+(v')=o(n)$.
Lemma~\ref{lem:tree-completion} again completes
the required packing.

\smallskip
\noindent\textit{Subcase 2.3: Every source has fewer
than $2r$ non-neighbors in $T$.}

Every source then has degree greater than $t-1-2r$.
Two sources cannot be adjacent, so their incident
edge sets in the underlying tree are disjoint.
If there were two sources, their degrees would
therefore sum to at most $t-1$. But, since
$r=o(n)$ and $t=\Theta(n)$, their degree sum would
be greater than
\[
2(t-1-2r)>t-1
\]
for sufficiently large $n$. Thus $T$ has a unique
source $u_0$, and
\[
d_T(u_0)>t-1-2r.
\]

At most $t-1-d_T(u_0)$ neighbors of $u_0$ are not
leaves. Indeed, each such neighbor is incident with
an edge not meeting $u_0$, and these edges are distinct.
Consequently, the number of leaf neighbors of $u_0$
is at least
\[
2d_T(u_0)-(t-1)>t-1-4r.
\]
Since $r=o(t)$, this gives at least $r+1$ leaf
neighbors for sufficiently large $n$.

Let
\[
S'=\{w'\in V(J'):w'v'\notin A(D')\}.
\]
Then $|S'|=s$. Choose $y'\in S'$ with minimum outdegree
in $J'$ among the vertices of $S'$. Averaging gives
\[
d_{J'}^+(y')\le\frac{|A(J')|}{s}=o(n),
\]
because $|A(J')|=O(n)$ and $s\to\infty$.

By the proof of Lemma~\ref{lem:min-out}, this choice of $y'$
ensures that $V(J')\setminus N_{J'}^+(y')$ covers at least
$\min\{|A(J')|,s\}\ge r$ arcs.
Starting with the vertex $y'$, add vertices from
\[
V(J')\setminus\bigl(N_{J'}^+(y')\cup\{y'\}\bigr)
\]
until at least $r$ arcs are covered. Whenever fewer
than $r$ arcs are covered, an uncovered arc has
an endpoint in this set: the whole complement
of $N_{J'}^+(y')$ covers at least $r$ arcs, and every
arc incident with $y'$ is already covered.
Each addition covers a new arc, so the set $Z'$
of added vertices has size at most $r$.
Thus $\{y'\}\cup Z'$ covers at least $r$ arcs of $J'$.

Map $u_0$ to $y'$, one leaf neighbor of $u_0$ to $v'$,
and $|Z'|$ other leaf neighbors bijectively to $Z'$.
There are enough leaf neighbors by the preceding
bound. These assignments form a partial packing $\phi$:
all the relevant source arcs leave $u_0$, while
$y'v'\notin A(D')$ and $Z'\cap N_{J'}^+(y')=\varnothing$.

Every prescribed vertex other than $u_0$ is a leaf
whose neighbor is already prescribed. Thus only
$u_0$ can impose restrictions on unassigned vertices.
Since its arcs are outgoing and $y'v'$ is absent,
\[
\max_{w\in V(T)\setminus\operatorname{dom}(\phi)}
d_{B_\phi}(w)
\le d_{J'}^+(y')=o(n).
\]
Lemma~\ref{lem:tree-completion} completes the packing.
Its image contains $v'$ and $\{y'\}\cup Z'$, giving
the required coverage of arcs in $J'$.

In every case, the packing of $T$ allows the two
remainders to pack, contradicting the assumption
that $D,D'$ are counterexamples.
\end{proof}

\section{An almost-universal vertex in the source digraph}

We now consider a vertex of $D$ incident with $n-o(n)$ arcs.
Deleting this vertex leaves only $o(n)$ arcs. We will choose
its image and prescribe the preimages of all neighbors of
that image so that the remaining restrictions can be handled
by Lemma~\ref{lem:one-list}.

\begin{lemma}\label{lem:source-universal}
Suppose \eqref{eq:bounds} holds and
\[
\Delta(\ud{D'})\le(1-\gamma)n
\]
for some fixed $\gamma>0$. If $D$ has a vertex $p$ with
$d_D(p)=n-o(n)$, then $D,D'$ pack for all sufficiently
large $n$.
\end{lemma}

\begin{proof}
Write $d_D(p)=n-s$ and put $F=D-p$. Then $s\ge m$,
$s=o(n)$, and
\begin{align}\label{afsm}
|A(F)|=|A(D)|-d_D(p)\le s-m=o(n).
\end{align}
Our aim is to choose an image $z'$ of $p$ and then assign
preimages to all neighbors of $z'$. We will choose these
preimages to be isolated in $F$, with at most one exception
of degree one.

After reversing all arcs in both digraphs if necessary,
assume that $d_D^-(p)\le d_D^+(p)$. Define
\[
X=V(F)\setminus N_D(p),
\qquad
Y=V(F)\setminus N_D^-(p).
\]
Thus $X$ consists of the complete non-neighbors of $p$,
while vertices of $Y$ can serve as preimages of in-neighbors
of $z'$, provided these are not also out-neighbors.
We have
\begin{align}\label{cges}
|X|\ge n-1-d_D(p)=s-1.
\end{align}
Moreover, since $d_D^-(p)\le d_D^+(p)$ and $d_D(p)=n-s$, 
\[
|Y|=n-1-d_D^-(p)
\ge n-1-\frac{n-s}{2}
=\frac{n+s-2}{2}
\ge\frac n2,
\]
where the last inequality uses $s\ge m\ge2$.
We choose $z'$ to have bounded indegree and at most one
out-neighbor. Let
\[
Z'=\{z'\in V(D'):d_{D'}^+(z')\le1\}.
\]
Since
\[
\begin{aligned}
2n-q-1\ge |A(D')|
&=\sum_{z'\in V(D')}d_{D'}^+(z')\\
&\ge\sum_{z'\notin Z'}d_{D'}^+(z')
\ge2(n-|Z'|).
\end{aligned}
\]
we obtain
\[
|Z'|\ge\frac{q+1}{2}>\frac{n}{2m}.
\]
Also,
\[
\min_{z'\in Z'}d_{D'}^-(z')
\le\frac{|A(D')|}{|Z'|}<4m.
\]
Choose $z'\in Z'$ with $d_{D'}^-(z')\le4m$ and assign
$p\mapsto z'$.

If $z'$ has an out-neighbor $w'$, choose its preimage
from $X$. This is possible with degree at most one in $F$,
because
\[
\min_{x\in X}d_F(x)
\le\frac{2|A(F)|}{|X|}
\overset{\eqref{afsm}, \eqref{cges}}\le\frac{2(s-m)}{s-1}<2.
\]
Choose such an $x$ and assign $x\mapsto w'$.
Since $x\in X$, this assignment creates no conflict with
$p\mapsto z'$ in either direction.

Every remaining neighbor of $z'$ is an in-neighbor and
not an out-neighbor. Assign distinct vertices of $Y$ that
are isolated in $F$ to these neighbors, avoiding $x$ if
it was chosen. There are enough candidates: by Remark~\ref{remark} with $d_0=0$, at most
$2|A(F)|$ vertices of $F$ are nonisolated, leaving at least
\[
|Y|-2|A(F)|-1\ge\frac n2-o(n)
\]
available vertices, whereas at most $4m$ are needed.
These assignments create no conflict with $p\mapsto z'$
because $vp\notin A(D)$ for every $v\in Y$.

Let $P\subseteq V(F)$ be the set of assigned preimages,
and let
\[
\phi:P\longrightarrow N_{D'}(z')
\]
be the resulting bijection. Then $|P|\le4m+1$, and every
vertex of $P$ is isolated in $F$, except possibly $x$,
whose degree is at most one. In particular, $P$ is
independent in $F$, so $\phi$ is a partial packing
of $F$ into $D'-z'$. Moreover,
\[
\left|
\left\{u\in V(F)\setminus P:
N_F(u)\cap P\ne\varnothing\right\}
\right|\le1.
\]
Thus at most one unassigned vertex has positive degree
in $B_\phi$.

If such a vertex $u$ exists, its only neighbor in $P$
is $x$, and $\phi(x)=w'$. It therefore has the allowed
list
\[
L'=V(D')\setminus
\bigl(\{z'\}\cup\phi(P)\cup N_{D'}(w')\bigr).
\]
By the maximum-degree assumption,
\[
\begin{aligned}
|L'|
&\ge n-1-|P|-d_{\ud{D'}}(w')
\ge\gamma n-4m-2
\ge\frac\gamma2(n-1)
\end{aligned}
\]
for sufficiently large $n$.

The digraphs $F$ and $D'-z'$ have order $n-1$ and,
respectively, $o(n)$ and $O(n)$ arcs. Since $m$ is fixed,
we also have $|P|=O(1)$. Lemma~\ref{lem:one-list}
therefore extends $\phi$ to a packing of $F$ into
$D'-z'$.

Adding $p\mapsto z'$ gives a packing of $D,D'$:
the absence of conflicts with $\phi$ was ensured above,
and every vertex outside $P$ maps to a complete
non-neighbor of $z'$.
\end{proof}

\section{The core and two buffers}

We now assume that, for some fixed $\gamma>0$,
\begin{equation}\label{eq:nonuniversal}
\Delta(\ud D),\Delta(\ud{D'})\le(1-\gamma)n.
\end{equation}
Thus every vertex has at least $\gamma n-1$ complete
non-neighbors in its own digraph. We first observe
that linearly many of these non-neighbors have bounded
total degree.

Choose an integer $d_0>16/\gamma$ and put
$\eta=\gamma/2$. By Remark~\ref{remark},
in either digraph the number of vertices of total degree
greater than $d_0$ is less than
\[
\frac{4n}{d_0+1}<\frac{\gamma n}{4}.
\]
Consequently, every vertex has at least
\[
\gamma n-1-\frac{\gamma n}{4}\ge\eta n
\]
complete non-neighbors of total degree at most $d_0$,
for all sufficiently large $n$.

Our next step is to select small sets containing
the vertices of largest total degree. We call these
sets cores. We need the maximum degrees outside
the cores to be small even after multiplication
by the size of a core.

Choose vertices $x_1,x_2$ of total degree at most one
from two distinct oriented tree-components of $D$.
Such a choice is possible because $D$ has at least
$m\ge2$ oriented tree-components, each containing
a leaf or consisting of an isolated vertex.
We will keep these two vertices outside the source core.

\begin{lemma}\label{lem:cores}
There exist sets
\[
C\subseteq V(D)\setminus\{x_1,x_2\},
\qquad
C'\subseteq V(D')
\]
of the same size $k$ such that
\[
k\to\infty,
\qquad k=o(n),
\]
\[
\Delta(D-C),\Delta(D'-C')=o(n),
\]
and
\begin{align}\label{kdelta}
k\bigl(\Delta(D-C)+\Delta(D'-C')\bigr)=o(n).
\end{align}
\end{lemma}

\begin{proof}
Order the vertices of $V(D)\setminus\{x_1,x_2\}$
as $v_1,\dots,v_{n-2}$, and those of $D'$ as
$v'_1,\dots,v'_n$, in nonincreasing order of
total degree. The sum of the degrees in these
two lists satisfies
\[
\sum_{i=1}^{n-2}d_D(v_i)
+\sum_{i=1}^{n}d_{D'}(v'_i)
\le2|A(D)|+2|A(D')|<6n.
\]
In particular,
\[
\sum_{j=\lceil\log n\rceil}^{\lfloor\sqrt n\rfloor}
\bigl(d_D(v_{j+1})+d_{D'}(v'_{j+1})\bigr)
\le6n.
\]
Put
\[
h=\sum_{j=\lceil\log n\rceil}^{\lfloor\sqrt n\rfloor}\frac1j.
\]
We claim that some integer
$\lceil\log n\rceil\le k\le\lfloor\sqrt n\rfloor$ satisfies
\[
k\bigl(d_D(v_{k+1})+d_{D'}(v'_{k+1})\bigr)
\le\frac{6n}{h}.
\]
Otherwise, for every such $k$ we would have
\[
d_D(v_{k+1})+d_{D'}(v'_{k+1})
>\frac{6n}{hk}.
\]
Summing over $k$ would then give
\[
\begin{aligned}
\sum_{k=\lceil\log n\rceil}^{\lfloor\sqrt n\rfloor}
\bigl(d_D(v_{k+1})+d_{D'}(v'_{k+1})\bigr)
&>\frac{6n}{h}
\sum_{k=\lceil\log n\rceil}^{\lfloor\sqrt n\rfloor}\frac1k
=6n,
\end{aligned}
\]
contrary to the preceding bound on the sum of the degrees.
Finally,
\[
h\ge
\int_{\lceil\log n\rceil}^{\lfloor\sqrt n\rfloor+1}
\frac{dx}{x}
=
\log\frac{\lfloor\sqrt n\rfloor+1}{\lceil\log n\rceil}
\longrightarrow\infty.
\]
Hence $6n/h=o(n)$, as required.

Set
\[
C=\{v_1,\dots,v_k\},
\qquad
C'=\{v'_1,\dots,v'_k\}.
\]
Every vertex outside $C\cup\{x_1, x_2\}$
has total degree in $D$ at most $d_D(v_{k+1})$.
The vertices $x_1,x_2$ have degree at most one;
they can exceed $d_D(v_{k+1})$ only when
$d_D(v_{k+1})=0$.
Thus
\[
\Delta(D-C)\le\max\{d_D(v_{k+1}),1\}.
\]
Similarly,
\[
\Delta(D'-C')\le d_{D'}(v'_{k+1}).
\]
Consequently,
\[
\begin{aligned}
k\bigl(\Delta(D-C)+\Delta(D'-C')\bigr)
&\le k\bigl(d_D(v_{k+1})+d_{D'}(v'_{k+1})\bigr)+k\\
&=o(n).
\end{aligned}
\]
The bounds on $k$ give $k\to\infty$ and $k=o(n)$.
The two maximum degrees are also $o(n)$, as required.
\end{proof}

We will pair the cores with buffers chosen from
large sets of low-degree vertices. Each candidate
buffer vertex will have at most one arc joining
it to its core, with opposite arcs counted separately.

Two distinct vertices $b_1,b_2\in V(D)\setminus C$ are
called compatible relative to $C$ if
\begin{equation}\label{eq:buffer-separation}
b_2\notin N_D(b_1),\qquad
\bigl(N_D(b_1)\setminus C\bigr)
\cap\bigl(N_D(b_2)\setminus C\bigr)=\varnothing.
\end{equation}
A set of vertices outside $C$ is compatible relative to $C$ if
every pair of distinct vertices in it is compatible. Compatibility in $D'$ relative
to $C'$ is defined analogously. Common neighbors inside the
core are allowed.

\begin{lemma}\label{lem:reservoirs}
Let $C\subseteq V(D)$ and $C'\subseteq V(D')$ satisfy
$|C|=|C'|=k=o(n)$. Define
\[
\begin{aligned}
\mathcal R
&=\{v\in V(D)\setminus C:
d_D(v)\le2,\ d_D(v,C)\le1\},\\
\mathcal R'
&=\{v\in V(D')\setminus C':
d_{D'}(v)\le3,\ d_{D'}(v,C')\le1\}.
\end{aligned}
\]
Then
\[
|\mathcal R|\ge\frac n6+\frac{5m}{6}-\frac{3k}{2},
\qquad
|\mathcal R'|\ge\frac{q+1}{2}-2k.
\]
\end{lemma}

\begin{proof}
We first estimate $|\mathcal R|$ in two ways.
By Remark~\ref{remark},
\[
|\{v\in V(D):d_D(v)\le2\}|
\ge n-\frac{2|A(D)|}{3}
\ge\frac{n+2m}{3}.
\]
Discarding the vertices in $C$ removes at most
$k$ candidates. Any remaining candidate excluded
from $\mathcal R$ satisfies $d_D(v,C)\ge2$. Clearly, 
there are at most $\frac12\sum_{c\in C}d_D(c)$
such vertices. Therefore
\[
|\mathcal R|
\ge\frac{n+2m}{3}-k
-\frac12\sum_{c\in C}d_D(c).
\]

For a second bound, consider the degree deficit
outside $C$:
\[
\begin{aligned}
\sum_{v\notin C}(2-d_D(v))
&=2(n-k)
-\sum_{v\in V(D)}d_D(v)
+\sum_{c\in C}d_D(c)\\
&\ge 2(n-k)
-2(n-m)
+\sum_{c\in C}d_D(c)\\
&=2m-2k+\sum_{c\in C}d_D(c).
\end{aligned}
\]
Only vertices of degree zero or one make positive
contributions. Every such vertex outside $C$
belongs to $\mathcal R$, and each contributes
at most two. Thus
\[
2|\mathcal R|
\ge2m-2k+\sum_{c\in C}d_D(c),
\]
giving
\[
|\mathcal R|
\ge m-k+\frac12\sum_{c\in C}d_D(c).
\]
Averaging the two bounds cancels the sum of core
degrees and yields
\[
|\mathcal R|
\ge\frac n6+\frac{5m}{6}-k
\ge\frac n6+\frac{5m}{6}-\frac{3k}{2}.
\]

For the target, the arc bound gives
\[
\sum_{v'\in V(D')}d_{D'}(v')\le4n-2q-2.
\]
Hence the degree deficit outside $C'$ satisfies
\[
\begin{aligned}
\sum_{v'\notin C'}(4-d_{D'}(v'))
&=4(n-k)
-\sum_{v'\in V(D')}d_{D'}(v')
+\sum_{c'\in C'}d_{D'}(c')\\
&\ge4(n-k) - (4n-2q-2)+\sum_{c'\in C'}d_{D'}(c')\\
&=2q+2-4k+\sum_{c'\in C'}d_{D'}(c').
\end{aligned}
\]
We now bound this deficit from above. If $v'\notin C'\cup\mathcal R'$ and $d_{D'}(v')\le3$,
then $2\le d_{D'}(v',C')\le d_{D'}(v')$.
Consequently,
\[
4-d_{D'}(v')\le2\le d_{D'}(v',C').
\]
Summing these inequalities, we obtain
\[
\begin{aligned}
\sum_{\substack{v'\notin C'\cup\mathcal R'\\d_{D'}(v')\le3}}
\bigl(4-d_{D'}(v')\bigr)
&\le
\sum_{\substack{v'\notin C'\cup\mathcal R'\\d_{D'}(v')\le3}}
d_{D'}(v',C')
\le\sum_{v'\notin C'}d_{D'}(v',C')
\le\sum_{c'\in C'}d_{D'}(c').
\end{aligned}
\]
Finally, each vertex in $\mathcal R'$ contributes at most
four to the deficit sum, while every vertex of degree
at least four contributes a nonpositive term. Hence
\[
\sum_{v'\notin C'}(4-d_{D'}(v'))
\le4|\mathcal R'|+\sum_{c'\in C'}d_{D'}(c').
\]
The lower and upper bounds for the deficit sum give
\[
\begin{aligned}
2q+2-4k+\sum_{c'\in C'}d_{D'}(c')
&\le\sum_{v'\notin C'}(4-d_{D'}(v'))
\le4|\mathcal R'|+\sum_{c'\in C'}d_{D'}(c').
\end{aligned}
\]
Therefore, 
\[
|\mathcal R'|
\ge\frac{2q+2-4k}{4}
=\frac{q+1}{2}-k
\ge\frac{q+1}{2}-2k,
\]
which proves the stated bound.
\end{proof}
\section{Partial packing of cores and buffers, and extension}
Choose $C,C'$ as in Lemma~\ref{lem:cores}, and put
\[
\Delta=\Delta(D-C),\qquad
\Delta'=\Delta(D'-C').
\]
Then
\[
k\to\infty,\qquad k=o(n),\qquad
k(\Delta+\Delta'+1)=o(n).
\]
Keep the constants $d_0,\eta$ chosen above, with $d_0\ge3$.

We will use the following observation for all subsequent greedy
choices. If $S\subseteq V(D)\setminus C$ and $|S|=O(k)$, then
\begin{equation}\label{eq:greedy-avoid}
\begin{aligned}
|C\cup S\cup N_D(S)|
&\le k+|S|+\sum_{v\in S}|N_D(v)\setminus C|\\
&\le k+|S|(\Delta+1)=o(n).
\end{aligned}
\end{equation}
The same statement holds in $D'$ with $C',\Delta'$.
Thus a candidate set of size $\Theta(n)$ always contains a vertex
outside the core, $S$, and $N_D(S)$, for sufficiently large $n$.

Let $\mathcal R,\mathcal R'$ be the sets in
Lemma~\ref{lem:reservoirs}. Their sizes are $\Theta(n)$, so we may
choose compatible sets relative to $C,C'$, respectively,
\[
B\subseteq\mathcal R,\qquad B'\subseteq\mathcal R',
\qquad |B|=|B'|=k,
\]
with $x_1,x_2\in B$. Indeed, at each step apply
\eqref{eq:greedy-avoid} to the vertices already chosen together
with their neighbors outside the core. This set has size $O(k)$,
because the chosen vertices have total degree at most two in $D$
and at most three in $D'$. Avoiding this set and its neighborhood
ensures compatibility. The prescribed vertices $x_1,x_2$ belong
to $\mathcal R$ and are compatible because they lie in distinct
weak components. We call $B,B'$ buffers.

\begin{lemma}[Packing the cores and buffers]\label{lem:local}
There is a set $\widetilde B'\subseteq V(D')\setminus C'$,
compatible relative to $C'$, with
\[
|\widetilde B'|=k,\qquad
|\widetilde B'\setminus B'|\le1,\qquad
d_{D'}(b')\le d_0\quad(b'\in\widetilde B'),
\]
and bijections
\[
\alpha:C\longrightarrow\widetilde B',\qquad
\beta:B\longrightarrow C'
\]
whose union $\phi=\alpha\cup\beta$ is a partial packing of $D$ into $D'$.
\end{lemma}

\begin{proof}
First try to use $B'$ without changing it. Fix a bijection
$\alpha:C\to B'$. Each $b\in B$ has at most one arc joining it
to $C$. If this arc has core endpoint $c$, then $\alpha(c)\in B'$
also has at most one arc joining it to $C'$. Consequently, at most
one value in $C'$ is forbidden for $\beta(b)$.

The bipartite graph of allowed assignments $B\to C'$ therefore
has degree at least $k-1$ at each vertex of $B$. Every nonempty
proper subset of $B$ satisfies Hall's condition. The whole set
fails it only if every vertex has exactly the same single
forbidden image. Thus $\alpha$ extends to a suitable $\beta$
whenever some vertex has no forbidden image or two vertices
have different forbidden images. Internal arcs of $C$ cause
no conflicts because $B'$ is independent, and $B$ itself is
independent.

If some $\alpha$ extends, take $\widetilde B'=B'$.
Otherwise every choice of $\alpha$ fails. In particular, every
$b\in B$ must have an arc joining it to $C$; a vertex without
such an arc would have no forbidden image. Choose one such arc
and, reversing all arcs in both digraphs if necessary, write it
as $cb$. We may choose $\alpha(c)$ to be any vertex of $B'$.
For $b$ to have a forbidden image in every such choice, every
vertex of $B'$ must have an outgoing arc to $C'$. Since these
vertices have at most one core arc, none has an incoming arc
from $C'$. It follows that no source buffer vertex can send
an arc to $C$, since it would then have no forbidden image.
We therefore have maps
\[
c:B\to C,\qquad c':B'\to C'
\]
such that all arcs between the cores and buffers are
\[
c(b)b\quad(b\in B),\qquad
b'c'(b')\quad(b'\in B').
\]
The neighbors $c(x_1),c(x_2)$ are distinct, since $x_1,x_2$
lie in distinct weak components. Hence $|c(B)|\ge2$.

If $|c'(B')|\ge2$, choose distinct vertices of $c(B)$ and map
them under $\alpha$ to two vertices of $B'$ with different
$c'$-values. The corresponding forbidden images for $\beta$
are different, so Hall's theorem gives a suitable $\beta$,
a contradiction. Thus $c'(B')=\{v'\}$ for some $v'\in C'$.
The only remaining configuration is
\begin{equation}\label{eq:star}
c(b)b\in A(D)\quad(b\in B),\qquad
b'v'\in A(D')\quad(b'\in B'),
\end{equation}
with no other arcs between the respective cores and buffers.

We now replace one target buffer vertex. Choose a complete
non-neighbor $y'$ of $v'$ with $d_{D'}(y')\le d_0$,
outside $C'\cup B'$ such that $B'\cup\{y'\}$ is compatible
relative to $C'$.
There are at least $\eta n$ initial candidates.
Apply the primed version of \eqref{eq:greedy-avoid} with
\[
S'=B'\cup\bigl(N_{D'}(B')\setminus C'\bigr).
\]
Here $|S'|\le4k$, so avoiding $C'\cup S'\cup N_{D'}(S')$
is possible and ensures all the required properties.

Choose $c_0\in c(B)$ for which
\[
B_0=\{b\in B:c(b)=c_0\}
\]
has the smallest positive size. Then $1\le|B_0|\le k/2$.
Choose $b_0\in B_0$ and $b'_0\in B'$, and assign
\[
c_0\mapsto y',\qquad b_0\mapsto v'.
\]
Map $C\setminus\{c_0\}$ bijectively onto
$B'\setminus\{b'_0\}$. Give the vertices of
$B_0\setminus\{b_0\}$ distinct images in
\[
(C'\setminus\{v'\})\setminus N_{D'}^+(y').
\]
There are enough images, because for sufficiently large $n$,
\[
k-1-d_0\ge k/2-1\ge|B_0|-1.
\]
Complete the assignment on $B$ to a bijection onto $C'$.

Every arc from $c_0$ to $B$ now has an absent image by construction.
Every other arc $c(b)b$ maps from $B'\setminus\{b'_0\}$ to
$C'\setminus\{v'\}$ and has an absent image by \eqref{eq:star}.
Finally, put
\[
\widetilde B'=(B'\setminus\{b'_0\})\cup\{y'\}.
\]
This set is compatible relative to $C'$ and hence independent.
Thus internal arcs of $C$ also have absent images, and the resulting
map is a partial packing. All vertices of $\widetilde B'$ have degree at most
$d_0$, since $d_0\ge3$.
\end{proof}

\begin{lemma}[Extending the partial packing]\label{lem:absorb}
Assume \eqref{eq:nonuniversal}. Let $C,C'$ be the cores from
Lemma~\ref{lem:cores}, and let
\[
B\subseteq V(D)\setminus C,\qquad
B'\subseteq V(D')\setminus C',\qquad |B|=|B'|=k,
\]
be compatible relative to $C,C'$, respectively, with all total
degrees at most $d_0$. Every partial packing with domain $C\cup B$ that maps $C$ onto $B'$
and $B$ onto $C'$ extends to a packing of $D$ into $D'$.
\end{lemma}

\begin{figure}[!b]
    \centering
    \begin{adjustbox}{width=0.9\linewidth}
        \begin{tikzpicture}
\path[use as bounding box] (0,0) rectangle (15.0,14.6);
\draw[draw=black!40,fill=black!1,line width=.65pt] (0.4000,9.8500) rectangle (2.6000,10.7500);
\node[anchor=center,text=black,font=\fontsize{11}{12}\selectfont,inner sep=0pt] at (1.5000,10.4700) {$C$};
\node[anchor=center,text=black!55,font=\fontsize{7.5}{8.5}\selectfont,inner sep=0pt] at (1.5000,10.1000) {arcs possible};
\draw[draw=black!40,fill=black!1,line width=.65pt] (3.4000,9.8500) rectangle (5.6000,10.7500);
\node[anchor=center,text=black,font=\fontsize{11}{12}\selectfont,inner sep=0pt] at (4.5000,10.4700) {$B$};
\node[anchor=center,text=black,font=\fontsize{7.5}{8.5}\selectfont,inner sep=0pt] at (4.5000,10.1000) {independent};
\draw[draw=black!40,fill=black!1,line width=.65pt] (6.4000,9.8500) rectangle (8.6000,10.7500);
\node[anchor=center,text=black,font=\fontsize{11}{12}\selectfont,inner sep=0pt] at (7.5000,10.4700) {$X$};
\node[anchor=center,text=black!55,font=\fontsize{7.5}{8.5}\selectfont,inner sep=0pt] at (7.5000,10.1000) {arcs possible};
\draw[draw=black!40,fill=black!1,line width=.65pt] (9.4000,9.8500) rectangle (11.6000,10.7500);
\node[anchor=center,text=black,font=\fontsize{11}{12}\selectfont,inner sep=0pt] at (10.5000,10.4700) {$Q$};
\node[anchor=center,text=black,font=\fontsize{7.5}{8.5}\selectfont,inner sep=0pt] at (10.5000,10.1000) {independent};
\draw[draw=black!40,fill=black!1,line width=.65pt] (12.4000,9.8500) rectangle (14.6000,10.7500);
\node[anchor=center,text=black,font=\fontsize{11}{12}\selectfont,inner sep=0pt] at (13.5000,10.4700) {$U$};
\node[anchor=center,text=black!55,font=\fontsize{7.5}{8.5}\selectfont,inner sep=0pt] at (13.5000,10.1000) {arcs possible};
\draw[draw=black!40,fill=black!1,line width=.65pt] (0.4000,5.5500) rectangle (2.6000,6.4500);
\node[anchor=center,text=black,font=\fontsize{11}{12}\selectfont,inner sep=0pt] at (1.5000,6.1700) {$B'$};
\node[anchor=center,text=black,font=\fontsize{7.5}{8.5}\selectfont,inner sep=0pt] at (1.5000,5.8000) {independent};
\draw[draw=black!40,fill=black!1,line width=.65pt] (3.4000,5.5500) rectangle (5.6000,6.4500);
\node[anchor=center,text=black,font=\fontsize{11}{12}\selectfont,inner sep=0pt] at (4.5000,6.1700) {$C'$};
\node[anchor=center,text=black!55,font=\fontsize{7.5}{8.5}\selectfont,inner sep=0pt] at (4.5000,5.8000) {arcs possible};
\draw[draw=black!40,fill=black!1,line width=.65pt] (6.4000,5.5500) rectangle (8.6000,6.4500);
\node[anchor=center,text=black,font=\fontsize{11}{12}\selectfont,inner sep=0pt] at (7.5000,6.1700) {$P'$};
\node[anchor=center,text=black,font=\fontsize{7.5}{8.5}\selectfont,inner sep=0pt] at (7.5000,5.8000) {independent};
\draw[draw=black!40,fill=black!1,line width=.65pt] (9.4000,5.5500) rectangle (11.6000,6.4500);
\node[anchor=center,text=black,font=\fontsize{11}{12}\selectfont,inner sep=0pt] at (10.5000,6.1700) {$Y'$};
\node[anchor=center,text=black!55,font=\fontsize{7.5}{8.5}\selectfont,inner sep=0pt] at (10.5000,5.8000) {arcs possible};
\draw[draw=black!40,fill=black!1,line width=.65pt] (12.4000,5.5500) rectangle (14.6000,6.4500);
\node[anchor=center,text=black,font=\fontsize{11}{12}\selectfont,inner sep=0pt] at (13.5000,6.1700) {$U'$};
\node[anchor=center,text=black!55,font=\fontsize{7.5}{8.5}\selectfont,inner sep=0pt] at (13.5000,5.8000) {arcs possible};
\node[anchor=west,text=black,font=\fontsize{10}{11}\selectfont,inner sep=0pt] at (0.0500,10.3000) {$D$};
\node[anchor=west,text=black,font=\fontsize{10}{11}\selectfont,inner sep=0pt] at (0.0500,6.0000) {$D'$};
\node[anchor=center,text=black,font=\fontsize{9.5}{10.5}\selectfont,inner sep=0pt] at (7.5000,14.0500){$X=N_{D}(B)\setminus C \qquad Y'=N_{D'}(B')\setminus C'$};
\draw[{Stealth[length=1.6mm,width=1.2mm]}-{Stealth[length=1.6mm,width=1.2mm]},draw=black!55,line width=.9pt] (1.5000,10.7800) .. controls (2.5000,11.3400) and (3.5000,11.3400) .. (4.5000,10.7800);
\draw[{Stealth[length=1.6mm,width=1.2mm]}-{Stealth[length=1.6mm,width=1.2mm]},draw=black!55,line width=.9pt] (1.5000,5.5200) .. controls (2.5000,4.9600) and (3.5000,4.9600) .. (4.5000,5.5200);
\draw[{Stealth[length=1.6mm,width=1.2mm]}-{Stealth[length=1.6mm,width=1.2mm]},draw=black!55,line width=.9pt] (1.5000,10.7800) .. controls (3.5000,12.2467) and (5.5000,12.2467) .. (7.5000,10.7800);
\draw[dashed,draw=black,line width=.9pt] (1.5000,5.5200) .. controls (3.5000,4.0533) and (5.5000,4.0533) .. (7.5000,5.5200);
\node[anchor=center,text=black,font=\fontsize{10}{11}\selectfont,fill=white,inner sep=1pt] at (4.5000,4.4200) {$\varnothing$};
\draw[{Stealth[length=1.6mm,width=1.2mm]}-{Stealth[length=1.6mm,width=1.2mm]},draw=black!55,line width=.9pt] (1.5000,10.7800) .. controls (4.5000,13.2600) and (7.5000,13.2600) .. (10.5000,10.7800);
\draw[{Stealth[length=1.6mm,width=1.2mm]}-{Stealth[length=1.6mm,width=1.2mm]},draw=black!55,line width=.9pt] (1.5000,5.5200) .. controls (4.5000,3.0400) and (7.5000,3.0400) .. (10.5000,5.5200);
\draw[{Stealth[length=1.6mm,width=1.2mm]}-{Stealth[length=1.6mm,width=1.2mm]},draw=black!55,line width=.9pt] (1.5000,10.7800) .. controls (5.5000,14.3133) and (9.5000,14.3133) .. (13.5000,10.7800);
\draw[dashed,draw=black,line width=.9pt] (1.5000,5.5200) .. controls (5.5000,1.9867) and (9.5000,1.9867) .. (13.5000,5.5200);
\node[anchor=center,text=black,font=\fontsize{10}{11}\selectfont,fill=white,inner sep=1pt] at (7.5000,2.8700) {$\varnothing$};
\draw[{Stealth[length=1.6mm,width=1.2mm]}-{Stealth[length=1.6mm,width=1.2mm]},draw=black!55,line width=.9pt] (4.5000,10.7800) .. controls (5.5000,11.3400) and (6.5000,11.3400) .. (7.5000,10.7800);
\draw[{Stealth[length=1.6mm,width=1.2mm]}-{Stealth[length=1.6mm,width=1.2mm]},draw=black!55,line width=.9pt] (4.5000,5.5200) .. controls (5.5000,4.9600) and (6.5000,4.9600) .. (7.5000,5.5200);
\draw[dashed,draw=black,line width=.9pt] (4.5000,10.7800) .. controls (6.5000,12.2467) and (8.5000,12.2467) .. (10.5000,10.7800);
\node[anchor=center,text=black,font=\fontsize{10}{11}\selectfont,fill=white,inner sep=1pt] at (7.5000,11.8800) {$\varnothing$};
\draw[{Stealth[length=1.6mm,width=1.2mm]}-{Stealth[length=1.6mm,width=1.2mm]},draw=black!55,line width=.9pt] (4.5000,5.5200) .. controls (6.5000,4.0533) and (8.5000,4.0533) .. (10.5000,5.5200);
\draw[dashed,draw=black,line width=.9pt] (4.5000,10.7800) .. controls (7.5000,13.2600) and (10.5000,13.2600) .. (13.5000,10.7800);
\node[anchor=center,text=black,font=\fontsize{10}{11}\selectfont,fill=white,inner sep=1pt] at (9.0000,12.6400) {$\varnothing$};
\draw[{Stealth[length=1.6mm,width=1.2mm]}-{Stealth[length=1.6mm,width=1.2mm]},draw=black!55,line width=.9pt] (4.5000,5.5200) .. controls (7.5000,3.0400) and (10.5000,3.0400) .. (13.5000,5.5200);
\draw[dashed,draw=black,line width=.9pt] (7.5000,10.7800) .. controls (8.5000,11.3400) and (9.5000,11.3400) .. (10.5000,10.7800);
\node[anchor=center,text=black,font=\fontsize{10}{11}\selectfont,fill=white,inner sep=1pt] at (9.0000,11.2000) {$\varnothing$};
\draw[dashed,draw=black,line width=.9pt] (7.5000,5.5200) .. controls (8.5000,4.9600) and (9.5000,4.9600) .. (10.5000,5.5200);
\node[anchor=center,text=black,font=\fontsize{10}{11}\selectfont,fill=white,inner sep=1pt] at (9.0000,5.1000) {$\varnothing$};
\draw[{Stealth[length=1.6mm,width=1.2mm]}-{Stealth[length=1.6mm,width=1.2mm]},draw=black!55,line width=.9pt] (7.5000,10.7800) .. controls (9.5000,12.2467) and (11.5000,12.2467) .. (13.5000,10.7800);
\draw[{Stealth[length=1.6mm,width=1.2mm]}-{Stealth[length=1.6mm,width=1.2mm]},draw=black!55,line width=.9pt] (7.5000,5.5200) .. controls (9.5000,4.0533) and (11.5000,4.0533) .. (13.5000,5.5200);
\draw[{Stealth[length=1.6mm,width=1.2mm]}-{Stealth[length=1.6mm,width=1.2mm]},draw=black!55,line width=.9pt] (10.5000,10.7800) .. controls (11.5000,11.3400) and (12.5000,11.3400) .. (13.5000,10.7800);
\draw[{Stealth[length=1.6mm,width=1.2mm]}-{Stealth[length=1.6mm,width=1.2mm]},draw=black!55,line width=.9pt] (10.5000,5.5200) .. controls (11.5000,4.9600) and (12.5000,4.9600) .. (13.5000,5.5200);
\draw[densely dotted,-{Stealth[length=1.8mm,width=1.2mm]},draw=black,line width=.9pt] (1.5000,9.8100) .. controls (1.5000,8.7033) and (1.5000,7.5967) .. (1.5000,6.4900);
\node[anchor=center,text=black,font=\fontsize{9}{10}\selectfont,fill=white,inner sep=1pt] at (0,8.1500) {$\phi$};
\node[anchor=center,text=black,font=\fontsize{9}{10}\selectfont,fill=white,inner sep=1pt] at (1.5000,8.1500) {$\alpha$};
\draw[densely dotted,-{Stealth[length=1.8mm,width=1.2mm]},draw=black,line width=.9pt] (4.5000,9.8100) .. controls (4.5000,8.7033) and (4.5000,7.5967) .. (4.5000,6.4900);
\node[anchor=center,text=black,font=\fontsize{9}{10}\selectfont,fill=white,inner sep=1pt] at (4.5000,8.1500) {$\beta$};
\draw[densely dotted,-{Stealth[length=1.8mm,width=1.2mm]},draw=black,line width=.9pt] (7.5000,9.8100) .. controls (7.5000,8.7033) and (7.5000,7.5967) .. (7.5000,6.4900);
\node[anchor=center,text=black,font=\fontsize{9}{10}\selectfont,fill=white,inner sep=1pt] at (7.5000,8.1500) {$x\mapsto p'_x$};
\draw[densely dotted,-{Stealth[length=1.8mm,width=1.2mm]},draw=black,line width=.9pt] (10.5000,9.8100) .. controls (10.5000,8.7033) and (10.5000,7.5967) .. (10.5000,6.4900);
\node[anchor=center,text=black,font=\fontsize{9}{10}\selectfont,fill=white,inner sep=1pt] at (10.5000,8.1500) {$q_{y'}\mapsto y'$ };
\node[anchor=center,text=black!55,font=\fontsize{8}{9}\selectfont,inner sep=0pt] at (13.5000,8.1500) {unassigned};
\node[anchor=center,text=black,font=\fontsize{8.5}{9.5}\selectfont,inner sep=0pt] at (7.5000,2.1200) {Additional vertexwise nonadjacencies};
\draw[draw=black!40,fill=black!1,line width=.65pt] (0.2500,0.5500) rectangle (7.2500,1.8300);
\draw[draw=black!40,fill=black!1,line width=.65pt] (7.7500,0.5500) rectangle (14.7500,1.8300);
\draw[draw=black,fill=white,line width=.7pt] (1.75,1.08) circle (.07);
\draw[draw=black,fill=white,line width=.7pt] (5.75,1.08) circle (.07);
\draw[draw=black,fill=white,line width=.7pt] (9.25,1.08) circle (.07);
\draw[draw=black,fill=white,line width=.7pt] (13.25,1.08) circle (.07);
\draw[dashed,draw=black,line width=.9pt] (1.8500,1.0800) .. controls (3.1167,1.0800) and (4.3833,1.0800) .. (5.6500,1.0800);
\node[anchor=center,text=black,font=\fontsize{10}{11}\selectfont,fill=white,inner sep=1pt] at (3.7500,1.0800) {$\varnothing$};
\draw[dashed,draw=black,line width=.9pt] (9.3500,1.0800) .. controls (10.6167,1.0800) and (11.8833,1.0800) .. (13.1500,1.0800);
\node[anchor=center,text=black,font=\fontsize{10}{11}\selectfont,fill=white,inner sep=1pt] at (11.2500,1.0800) {$\varnothing$};
\node[anchor=center,text=black,font=\fontsize{8.5}{9.5}\selectfont,inner sep=0pt] at (1.7500,1.5100) {$\alpha^{-1}(b'(y'))$};
\node[anchor=center,text=black,font=\fontsize{9}{10}\selectfont,inner sep=0pt] at (5.7500,1.5100) {$q_{y'}$};
\node[anchor=center,text=black,font=\fontsize{9}{10}\selectfont,inner sep=0pt] at (9.2500,1.5100) {$\beta(b(x))$};
\node[anchor=center,text=black,font=\fontsize{9}{10}\selectfont,inner sep=0pt] at (13.2500,1.5100) {$p'_x$};
\node[anchor=center,text=black,font=\fontsize{8}{9}\selectfont,inner sep=0pt] at (1.7500,0.7600) {$\in C$};
\node[anchor=center,text=black,font=\fontsize{8}{9}\selectfont,inner sep=0pt] at (5.7500,0.7600) {$\in Q$};
\node[anchor=center,text=black,font=\fontsize{8}{9}\selectfont,inner sep=0pt] at (9.2500,0.7600) {$\in C'$};
\node[anchor=center,text=black,font=\fontsize{8}{9}\selectfont,inner sep=0pt] at (13.2500,0.7600) {$\in P'$ };
\draw[{Stealth[length=1.6mm,width=1.2mm]}-{Stealth[length=1.6mm,width=1.2mm]},draw=black!55,line width=.9pt] (0.3500,0.2200) .. controls (0.6833,0.2200) and (1.0167,0.2200) .. (1.3500,0.2200);
\node[anchor=west,text=black!55,font=\fontsize{7.7}{8.7}\selectfont,inner sep=0pt] at (1.6000,0.2200) {arcs may occur};
\draw[dashed,draw=black,line width=.9pt] (5.0000,0.2200) .. controls (5.3333,0.2200) and (5.6667,0.2200) .. (6.0000,0.2200);
\node[anchor=west,text=black,font=\fontsize{7.7}{8.7}\selectfont,inner sep=0pt] at (6.2500,0.2200) {no arcs in either direction};
\draw[densely dotted,-{Stealth[length=1.8mm,width=1.2mm]},draw=black,line width=.9pt] (10.7000,0.2200) .. controls (11.0333,0.2200) and (11.3667,0.2200) .. (11.7000,0.2200);
\node[anchor=west,text=black,font=\fontsize{7.7}{8.7}\selectfont,inner sep=0pt] at (11.9500,0.2200) {bijection};
        \end{tikzpicture}
    \end{adjustbox}
\caption{Illustrating a partial packing $\phi$ in 
Lemma~\ref{lem:absorb}.}
\label{fig:packing-absorb}
\end{figure}
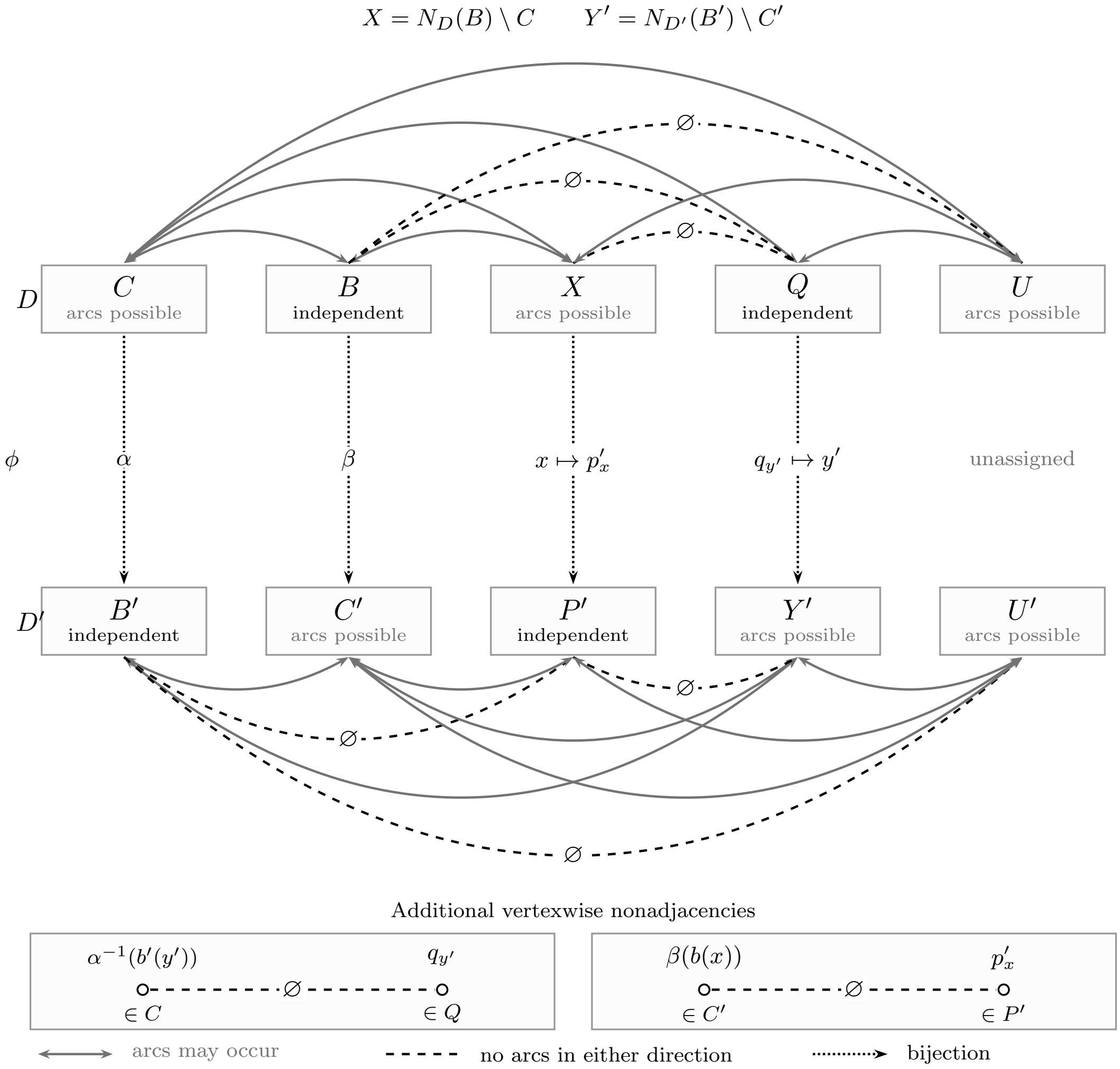

\begin{proof}
Write the given bijections as $\alpha:C\to B'$ and $\beta:B\to C'$,
and put
\[
X=N_D(B)\setminus C,\qquad
Y'=N_{D'}(B')\setminus C'.
\]
Then
\begin{align}\label{xyd0}
|X|,|Y'|\le d_0k.
\end{align}
Compatibility gives unique neighbors $b(x),b'(y')$ satisfying
\[
\begin{aligned}
N_D(x)\cap B&=\{b(x)\} &&(x\in X),\\
N_{D'}(y')\cap B'&=\{b'(y')\} &&(y'\in Y').
\end{aligned}
\]
Choose distinct vertices $p'_x$ $(x\in X)$ and $q_{y'}$ $(y'\in Y')$
so that
\[
\begin{gathered}
P'=\{p'_x:x\in X\}\subseteq V(D')\setminus(C'\cup B'\cup Y'),\\
d_{D'}(p'_x)\le d_0,\qquad
p'_x\notin N_{D'}(\beta(b(x)))\quad(x\in X),\\
N_{D'}(P')\cap(P'\cup B'\cup Y')=\varnothing,
\end{gathered}
\]
and
\[
\begin{gathered}
Q=\{q_{y'}:y'\in Y'\}\subseteq V(D)\setminus(C\cup B\cup X),\\
d_D(q_{y'})\le d_0,\qquad
q_{y'}\notin N_D(\alpha^{-1}(b'(y')))\quad(y'\in Y'),\\
N_D(Q)\cap(Q\cup B\cup X)=\varnothing.
\end{gathered}
\]
Each choice starts with at least $\eta n$ candidates.
Apply \eqref{eq:greedy-avoid} to $B'\cup Y'$ together with
the vertices already chosen for $P'$, and to $B\cup X$ together
with those already chosen for $Q$. Both sets have size $O(k)$,
so only $o(n)$ candidates are excluded at each step.

Extend the given map to $\phi$ by assigning
\[
x\mapsto p'_x\quad(x\in X),\qquad
q_{y'}\mapsto y'\quad(y'\in Y').
\]
Arcs between $B$ and $X$ have absent images by the choice of
$p'_x$. Arcs between $C$ and $X$ map between $B'$ and $P'$,
where there are no arcs, and arcs within $X$ map into the independent
set $P'$. There are no arcs within $Q$ or between $Q$ and $B\cup X$.
For $c\in C$ and $y'\in Y'$, a conflict between $c$ and
$q_{y'}$ is excluded by
\[
\begin{aligned}
\alpha(c)\in N_{D'}(y')
&\Longrightarrow \alpha(c)=b'(y')\\
&\Longrightarrow c=\alpha^{-1}(b'(y'))\notin N_D(q_{y'}).
\end{aligned}
\]
Thus $\phi$ is a partial packing, see also Figure \ref{fig:packing-absorb} for an illustration.

Let
\[
\begin{aligned}
U&=V(D)\setminus(C\cup B\cup X\cup Q),\\
U'&=V(D')\setminus(C'\cup B'\cup P'\cup Y').
\end{aligned}
\]
Since
\[
N_D(B)\subseteq C\cup X,\qquad
N_{D'}(B')\subseteq C'\cup Y',
\]
only $X\to P'$ and $Q\to Y'$ contribute to $B_\phi$.
For $u\in U$ and $u'\in U'$, therefore,
\[
\begin{aligned}
d_{B_\phi}(u)
&\le\sum_{x\in X}d_{D'}(p'_x,U')
   +\sum_{y'\in Y'}d_{D'}(y',U')
\le |X|d_0+|Y'|\Delta',\\
d_{B_\phi}(u')
&\le\sum_{x\in X}d_D(x,U)
   +\sum_{y'\in Y'}d_D(q_{y'},U)
\le |X|\Delta+|Y'|d_0.
\end{aligned}
\]
Consequently,
\[
\begin{aligned}
\Delta(B_\phi)
&\le |X|\max\{\Delta,d_0\}
     +|Y'|\max\{\Delta',d_0\}\\
&\overset{\eqref{xyd0}}\le d_0k(\Delta+\Delta'+2d_0)\overset{\eqref{kdelta}}=o(n).
\end{aligned}
\]

The two remaining sets have the same size
\[
N=n-2k-|X|-|Y'|=n-O(k)=n-o(n).
\]
Since $N=n-o(n)$, for all sufficiently large $n$ we have
\[
|E(\ud D[U])|\le n-m<3N,
\qquad
|E(\ud{D'}[U'])|\le2n-q-1<3N.
\]
Moreover,
\[
\max\{\Delta(\ud D[U]),\Delta(\ud{D'}[U']),\Delta(B_\phi)\}
=o(N)\le10^{-3}N
\]
for sufficiently large $n$, so Lemma~\ref{lem:list} applies.
The resulting bijection $U\to U'$ avoids
all forbidden assignments and packs the two underlying graphs,
so it extends $\phi$ to a packing of $D,D'$.
\end{proof}

\FloatBarrier
\section{Conclusion of the \texorpdfstring{fixed-$m$}{fixed-m} proof}

\begin{proof}[Proof of Theorem~\ref{thm:fixed}]
Suppose that for some fixed $m$ there are counterexamples with
$n\to\infty$. After passing to a subsequence, either
\[
\Delta(\ud{D'})=n-o(n),
\]
or $\Delta(\ud{D'})\le(1-\gamma)n$ for some fixed $\gamma>0$.
The first case contradicts Lemma~\ref{lem:target-universal}.

In the second case, pass to a further subsequence and apply the
same dichotomy to $\Delta(\ud D)$. If
$\Delta(\ud D)=n-o(n)$, choose a vertex $p$ attaining this maximum.
Then
\[
n-o(n)=|N_D(p)|\le d_D(p)\le|A(D)|\le n-m,
\]
so $d_D(p)=n-o(n)$ and Lemma~\ref{lem:source-universal} applies.

Otherwise, decreasing $\gamma$ if necessary, we have
\[
\Delta(\ud D),\Delta(\ud{D'})\le(1-\gamma)n.
\]
Choose vertices $x_1,x_2$ of total degree at most one from two
distinct oriented tree-components of $D$. Choose the cores
$C,C'$ by Lemma~\ref{lem:cores}, and the compatible buffers
$B,B'$ as constructed before Lemma~\ref{lem:local}, with
$x_1,x_2\in B$.

Lemma~\ref{lem:local} gives a set $\widetilde B'$, compatible
relative to $C'$ and with all total degrees at most $d_0$,
and a partial packing $\phi$ satisfying
\[
\phi(C)=\widetilde B',
\qquad
\phi(B)=C'.
\]
The buffers $B,\widetilde B'$ therefore satisfy the assumption
of Lemma~\ref{lem:absorb}. Applying that lemma with
$\widetilde B'$ in place of $B'$ extends $\phi$ to a packing
of $D,D'$.

Every case contradicts the choice of counterexamples.
\end{proof}

\begin{corollary}\label{cor:all}
For all sufficiently large $n$ and every integer $2\le m\le n/2$,
\[
\mu(n,n-m)=2n-\left\lfloor\frac nm\right\rfloor.
\]
\end{corollary}

\begin{proof}
For $2\le m\le92$, Theorem~\ref{thm:fixed} applies simultaneously
once $n\ge\max_{2\le m\le92}n_0(m)$. For $m\ge93$ and $n\ge31m$,
the required lower bound follows from Cisi\'nski--\.{Z}ak~\cite{CZ}.
The only remaining range is $m>n/31$. For sufficiently large $n$,
\[
m>\frac n{31}\ge\sqrt{8n}+418275,
\]
so Konarski--\.{Z}ak~\cite{KZ} gives the lower bound in this range.

For the matching upper bound, put $q=\lfloor n/m\rfloor\ge2$ and
partition $n$ vertices into $m$ sets, each of size $q$ or $q+1$.
In each set choose a center and direct one arc from every other
vertex to that center. The resulting digraph $D$ has $n-m$ arcs.
Construct $D'$ by taking all $n-1$ arcs directed out of one vertex
$w'$, together with $n-q+1$ arcs directed into $w'$ and no other arcs.
Thus $|A(D')|=2n-q$.

These digraphs do not pack. Every non-center vertex of $D$ has an
out-neighbor, so it cannot be mapped to $w'$. On the other hand,
each center has at least $q-1$ in-neighbors, whereas the number of
vertices distinct from $w'$ that do not send an arc to $w'$ is
\[
n-1-(n-q+1)=q-2.
\]
Thus no center can be mapped to $w'$ either. Since a packing would
be a bijection, this is impossible. Hence
$\mu(n,n-m)\le2n-q$, completing the proof.
\end{proof}

\end{document}